\documentclass{amsart}
\usepackage{hyperref}
\usepackage{enumerate}

 \newtheorem{Theorem}{Theorem}
 \newtheorem{Lemma}{Lemma}
 
\newtheorem{Proposition}{Proposition}

\theoremstyle{definition}
\newtheorem*{claim}{Claim}

 \newtheorem{Definition}{Definition}

 \newcommand{\T}{\mathbb T}
\newcommand{\E}{\mathbb E}
\newcommand{\PP}{\mathbb P}
 
 \newcommand{\R}{\mathbb R}

\newcommand{\bL}{\bar{L}}
\newcommand{\bH}{\bar{H}}
\newcommand{\af}{\alpha}
\newcommand{\cal}{\mathcal}
 \newcommand{\fui}{\varphi}
 \newcommand{\ep}{\varepsilon}
 \newcommand{\ga}{\gamma}
  \newcommand{\ka}{\kappa}
 \newcommand{\Ga}{\Gamma}
\newcommand{\To}{\longrightarrow}
 \newcommand{\de}{\delta}
 
\newcommand{\om}{\omega}

 \newcommand{\te}{\theta}

 \newcommand{\bh}{\bar h}

\newcommand{\diver}{\operatorname{div}}

\newcommand{\lap}{\bigtriangleup}

\newcommand{\la}{\lambda}

\begin{document}
\title{Vanishing discount and viscosity of Hamilton-Jacobi equations}
\author [R.  Iturriaga,]{Renato Iturriaga}
\address{Cimat, Valenciana Guanajuato 36000, M\'exico}
\email{renato@cimat.mx}
\author [H. S\'anchez Morgado]{ H\'ector S\'anchez Morgado}
\address{Instituto de Matem\'aticas, UNAM. Ciudad Universitaria C. P. 04510, Cd. de M\'exico, M\'exico.}
\email{hector@math.unam.mx}
\subjclass[2020]{Primary: 37J50, 49L25; Secondary: 70H20}
 \keywords{viscosity solution, Hamilton-Jacobi equation, Aubry-Mather set}
\maketitle

\begin{abstract}
  In the recent papers \cite{WZ}, \cite{MNT}, the authors study the
  combined vanishing discount and viscosity limit of a Hamilton-Jacobi
  equation. Paper \cite{WZ} studies the case when the viscosity vanishes
  faster than the discount, obtaining a very general result. For mechanical Hamiltonians,
  paper \cite{MNT} studies the cases when the discount vanishes as fast or
  faster than the viscosity.
  In this paper we generalize the results of \cite{MNT} to  Lagrangian that
  have as  Aubry set a finite collection of hyperbolic periodic 
  orbits of the Euler-Lagrange flow.
\end{abstract}

\section{Introduction}

 Let $L\in C^3(\T^d\times\R^d)$ be
 \begin{description}
   \item [Strictly convex] There is  $\ka>0$ such that for all
  $x\in\T^d$, $v,w\in \R^d$
  \[\partial_{vv}^2L(x,v)  (w,w)\ge\ka\|w\|^2.\]  
  \item [Superlinear] For all $x\in\T^d$
    \[\lim_{\|v\|\To\infty}\frac{L(x,v)}{\|v\|}=+\infty\]
\end{description}
and let $H:\T^d\times\R^d\To\R$ be its Legendre transform
\[H(x,p)=\max_{v\in \R^d}\ p\cdot v-L(x,v).\]
There is only one constant $c$ such that the Hamilton-Jacobi equation
\begin{equation}
\label{eq:HJsv}
 H(x, D\phi(x))=c.
\end{equation}
has solutions $\phi :\T^d\To\R$.   The constant  is called
``Ma\~n\'e's critical value"
(\cite{Mane}, \cite{FathiN}). To get the existence of solutions,
one should not consider classical (that is, $C^1$)
solutions but ``viscosity solutions'', a notion defined by Crandall,
Evans and Lions (see \cite{Barles}, \cite{Bardi}, and
Section 2). However 
there might, in general, be several such
solutions: obviously, they are defined up to additive constants, but there may
also exist different solutions which do not differ by a constant.
Roughly speaking, the family of solutions is parametrized by the
values taken at the static classes (see \cite{gonzalo}, and Section 2).

We first consider the selection of a particular viscosity solution
approximating with the  discounted viscous Hamilton-Jacobi equation:
\begin{equation}\label{eq:HJdv}
\af(\ep)\phi-\ep\lap\phi(x)+H(x, D\phi(x) ) =c 
\end{equation}
in the case $0<\af(\ep)=O(\ep)$.
We will use information  about the viscous Hamilton-Jacobi equation:
\begin{equation}\label{eq:HJcv}
-\ep\lap\phi(x)+H(x, D\phi(x) ) =c(\ep)
\end{equation}
As in the inviscid case, there is only one constant,
$c(\ep )$, such that the viscous Hamilton-Jacobi equation admits
solutions. However, in the viscous case, the solution is unique,
up to an additive constant; we denote it $\fui_\ep$.
We will also consider the discounted viscous Hamilton-Jacobi equation:
\begin{equation}\label{HJSdv}
   \af(\ep)\phi(x)-\ep\lap\phi(x)+H(x, D\phi(x) ) =c(\ep).
\end{equation}
in the case $0<\af(\ep)=o(\ep)$.

\section{Preliminaries and Statement}
\subsection{Viscosity Solutions}
It is well known that there do not necessarily exist global $C^1$
solutions of equation \eqref{eq:HJsv}. The appropriate sense of a weak
solution is the notion of viscosity solution, (see
\cite{Barles}, \cite{Bardi}):
\begin{Definition}\label{defviscosity}
A continuous function $\phi:\T^d\To\R$ is called a
{\em backward viscosity solution} of equation \eqref{eq:HJsv}
if it satisfies the two properties:
\begin{enumerate}
  \item
If $ v$ is a $C^1$ function and $\phi-v$ has a local
maximum at $x$ then
  $$H(x,Dv(x)) \le c,$$
  \item
If $ v$ is a $C^1$ function and $\phi-v$ has a local
minimum at $x$ then
  $$H(x,Dv(x)) \ge c.$$
\end{enumerate}
\end{Definition}
Under our assumptions on $H$, viscosity solutions of
\eqref{eq:HJsv} are Lipschitz (Lemma \ref{lip-semi}), and exist
for a unique value of $c$ (\cite{FathiN}).
Besides, a function $v$ is a backward viscosity solution of \eqref{eq:HJsv}
if and only if it solves the following fixed point problem: for
all $x\in\T^d$ and for all $t\geq 0$,

\begin{equation}
  \label{eq:lax}
  v(x)=\inf_{\gamma  :[0,t]\rightarrow \T^d,
\gamma(t)=x}\{v(\gamma(0))+\int_0^t {L}(\gamma(s),\dot\gamma(s))ds\} +ct
\end{equation}

As we will see in Lemma \ref{lip-semi} the families of solutions of
\eqref{eq:HJdv}, \eqref{eq:HJcv} \eqref{HJSdv}
are equi-Lipschitz.
A nice feature of the notion of viscosity solution is the stability
theorem (\cite{Barles}, \cite{Bardi}), which says that limits of
$(\phi_\ep)_{\ep\To 0}$ in the uniform topology have to be solutions
of the non-viscous equation \eqref{eq:HJsv}.

\subsection{Aubry set and static classes}\label{aubryset}

The constant $c$ in equation \eqref{eq:HJsv} can be characterized as
$\alpha (0) $ where $\alpha:R^d\To\R $ is Mather's function or ``effective
Hamiltonian" (see \cite{M},\cite{Mane}):
$$c=\alpha(0)=-\inf_\nu\{\int_{\T^d\times\R^d}L(x,v)d\nu(x,v)\},$$
where the $\inf$ is taken over the set of probability measures $\nu$ on
$\T^d\times\R^d$ which are invariant under the Euler-Lagrange flow of $L$.

We recall the definition of the  Peierls Barrier (\cite{FathiN})
$h:\T^d\times \T^d \To\R$. Define the action of a piecewise $C^1$
curve $\gamma:[0,T] \To\T^d$  as

$$A(\gamma)=\int_0^TL(\gamma(s),\dot \gamma(s))ds.$$

Given a constant $k\in\R$ and $x_1,x_2\in \T^d$ let
\begin{eqnarray*}
 h^k_T(x_1,x_2) &=&\inf\{A(\gamma)+kT| \gamma:[0,T]\To  \T^d
\;\mbox{joins $x_1$   and $x_2$}\},
\end{eqnarray*}
and
\begin{eqnarray*}
 h^k(x_1,x_2) &=&\liminf_{T\To\infty}h^k_T(x_1,x_2).
\end{eqnarray*}

Since time $T$ is not bounded, there is only one
possible value of $k$ that will make the function $h^k$ different from
being identically $-\infty $  or $\infty $, this is again Ma\~n\'e's
critical value $c$. We define $h_T=h^c_T$ and $h=h^c$ (it is shown in
\cite{FathiN} that, in the case of an autonomous system, $h_T$
actually converges uniformly to $h$). Note that, given a fixed
$y\in\T^d$, the function $x\mapsto h(y,x)$ is a backward viscosity solution.

The Aubry set ${\cal A}\subset \T^d$  is defined as:
$${\cal A}=\{x\in\T^d, h(x,x)=0\}.$$
In close relation to Mather's graph theorem (\cite{M}), it is  shown in
\cite{FathiN}, that the set ${\cal A}$ can be lifted, in a unique
way, to a set $\tilde{\cal A}\subset\T^d\times\R^d$. This set
projects homeomorphically to ${\cal A}$ through the usual
projection from $\T^d\times\R^d$ to $\T^d$, and is invariant
under the Euler-Lagrange flow. We also call the set $\tilde{\cal
A}$ ``Aubry set''. 

A crucial property of viscosity solutions
with respect to the Aubry set is the following:
if $(x_0,v_0)$ is an element of $\tilde{\cal A}$, and
$(x_t,v_t)_{t\in\R}$ is its orbit under the Euler-Lagrange flow, then
\begin{equation}\label{Aubry}u(x_T)-u(x_0)=
\int_0^T L(x_t,v_t)dt +cT
\end{equation}
for all $T$, if $u$ is a viscosity subsolution of \eqref{eq:HJsv} (see
\cite{FathiN}). Note also that, because of
\eqref{eq:lax}, one always have the inequality $u(x_T)-u(x_0)\leq
\int_0^T L(x_t,\dot x_t)dt +cT$ for an arbitrary curve $(x_t)$.

The ``static classes'' form a partition of $\cal A$,
defined by the equivalence relation on $\cal A$:  $x\sim y$ if and only if
$$h(x,y)+h(y,x)=0.$$
In the paper we assume that the Aubry set $\tilde{\cal A}$ is made up of
a finite union of hyperbolic periodic orbits of the Euler-Lagrange flow. 
This implies in particular that each static class is a periodic orbit. 

Viscosity solutions are completely determined by one value taken in
each static class, as shown in \cite{gonzalo}: 

Denote the static classes $S_i, 1\leq i\leq m$ and choose one point $x_i$
in each static class. For each $i\in[1,m]$, assign a value $\phi_i\in\R$. 
Because of the general properties recalled above, if there exists a
viscosity solution $\phi:\T^d\To\R$ of \eqref{eq:HJsv} such that
$\phi(x_i)=\phi_i$ for all $i\in[1,m]$, we must have $\phi_j-\phi_i
\le h(x_i,x_j)$ for all $i,j$. 
Conversely, if this necessary condition is satisfied, then there is a
unique viscosity $\phi$  solution of the Hamilton-Jacobi equation
having these prescribed  values. In fact it is given by
\begin{equation}
\label{caracphi} \phi(x)=\min\limits_{i}\ \phi_i+h(x_i,x).
\end{equation}

\subsection{Main result}

In the paper we assume that the Aubry set $\tilde{\cal A}$ is made up of
a finite union of hyperbolic critical points or periodic orbits of the
Euler-Lagrange flow. This implies in particular that each static class is
a point or the projection of a periodic orbit, say, $\ga_i:[0,T_i]\To \T^d$,
$i=1,\ldots,m$.
In all the paper we use a slightly abusive notation: we use the same
symbol $\gamma_i$ to denote the parametrized curve in $\T^d$, its
image, which is a subset of the torus, and its lift to the
tangent bundle, which is a periodic orbit of the Euler-Lagrange flow.

Fix a point $x_i$ in each static class, for instance $x_i=\ga_i(0)$, and let
$h_i(x)=h(x_i,x)$
(by the properties of viscosity solutions stated in paragraph 2.2,
replacing $x_i$ by another point in the same static class would only
modify $h_i$ by an additive constant). Because the periodic orbits
composing the Aubry set are hyperbolic, we prove below that $h_i$ is 
$C^2$ in a neighbourhood of $\ga_i$, and so we may define
\[\eta_i:=\frac 1{T_i}\int_0^{T_i}h_i(\ga_i(t))dt,\
  \la_i:=\frac 1{T_i}\int_0^{T_i} \lap h_i(\ga_i(t))dt\]
(In the case of a fixed point of the flow, that is, $T_i=0$, we let  $\eta_i=0$,
$\la_i:=\lap h_i(x_i)$.)
Note that $h_i(\ga_i(t))=h(x_i,\ga_i(t))=-h(\ga_i(t),x_i)$ and
$h(\ga_i(t),x)=h(\ga_i(t),x_i)+h(x_i,x)=-h_i(\ga_i(t))+h(x_i,x)$
\begin{Theorem}\label{main}
  As $\ep\rightarrow 0$
  \begin{enumerate}
  \item Suppose that $\af(\ep)/\ep\To a>0$, then  the solution
    $\phi_{\ep}$ of \eqref{eq:HJdv} converges uniformly to
 \[\phi(x)=\min_{1\le i\le m}\la_i/a-\eta_i+h(x_i,x)=
   \min_{1\le i\le m}\frac 1{T_i}\int_0^{T_i}(\lap h_i(\ga_i(t))/a+h(\ga_i(t),x))dt.\]

\item Suppose that $\la_I<\la_i$ for any $i\ne I$, and
  $\af(\ep)=o(\ep)$,  then the solution $\phi_{\ep}$ of \eqref{HJSdv} converges
 uniformly to
 \[\phi(x)=h(x_I,x)-\eta_I=\frac 1{T_I}\int_0^{T_I}h(\ga_I(t),x) dt.\]
\end{enumerate}
\end{Theorem}

\section{Preliminary facts}
\subsection{Variational formulations and estimates}
\label{sec:variation-estimates}
The solution to the viscous equation \eqref{eq:HJcv} can be
characterized by a variational formula analogous to \eqref{eq:lax}.
In the viscous case, we need to introduce a probability space $(\Omega,
{\cal B}, \PP)$ endowed with a brownian motion $W(t):\Omega\To \T^d$
on the flat $d$-torus. We denote $\E$ 
the expectation with respect to the probability measure $\PP$.
The solution to equation \eqref{eq:HJdv} is given by
\begin{equation}
    \label{eq:lax0}
    \phi_\ep(x)=\inf_v
    \E\Bigl(\int_0^\infty e^{-\af(\ep) s}(L(X_\ep(s),-v(s))+c)ds\Bigr),
  \end{equation}
where $v$ is an admissible progressively measurable control process,
and $X_\ep$ is the solution to  the stochastic differential equation
\begin{equation}
  \label{eq:stoc}
\begin{cases}
  dX_\ep(t) &=v(t)dt+\sqrt{2\ep}\,dW(t)\\
X_\ep(0)&=x.
 \end{cases}
\end{equation}
The solution $\phi_\ep$ satisfies dynamic programming formula
\begin{equation}
    \label{eq:dpf}
    \phi_\ep(x)=\inf_v
    \E\Bigl(e^{-\af(\ep)\tau}\phi_\ep(X_\ep(\tau))+\int_0^\tau e^{-\af(\ep) s}
(L(X_\ep(s),-v(s))+c)ds\Bigr).
  \end{equation}
$\tau$ is a stopping time

The solution to equation \eqref{eq:HJcv} satisfies Lax's formula
\begin{equation}
    \label{eq:lax1}
    \fui_\ep(x)=\inf_v \E\Bigl(\fui_\ep(X_\ep(\tau))+\int_0^\tau
L(X_\ep(s),-v(s))ds+c(\ep) \tau\Bigr),
\end{equation}
for a bounded stopping time $\tau$, see \cite{Flem} Lemma IV 3.1.

Moreover, the above infima are achieved in  \eqref{eq:lax0}, and we
have a description of the optimal $v$:
if we introduce the vector field  $u_\ep(x)=-\frac{\partial
H}{\partial p}(x, D\fui_\ep(x))$, and if we consider the solution of
the following stochastic differential equation:
\begin{equation}
  \label{eq:optistoc}
\begin{cases}
  dX_\ep(t) &=u_\ep(X_\ep(t))dt+\sqrt{2\ep}\,dW(t)\\
X_\ep(0)&=x,
 \end{cases}
\end{equation}
then the optimal control is given by the formula $v(t)=u_\ep(X_\ep(t))$.
See for example \cite{Flem}, Theorem IV 11.1.

\begin{Lemma}[\cite{AIPS},\cite{WZ}]\label{lip-semi}\quad
  \begin{enumerate} [(a)]
  \item 
  The families of solutions $(\fui_\ep)_{\ep\in[0,1]}$ of
  \eqref{eq:HJcv} and $(\phi_\ep)_{\ep\in[0,1]}$ 
  of \eqref{eq:HJdv}, \eqref{HJSdv} are uniformly Lipschitz and semiconcave.

\item The family $(\phi_\ep)_{\ep\in[0,1]}$ of solutions of
  \eqref{HJSdv} is uniformly bounded. 
\item If  $\liminf\limits_{\ep\to 0}\af(\ep)/\ep\in[0,1]$, the family
  $(\phi_\ep)_{\ep\in[0,1]}$  of solutions of \eqref{eq:HJdv} is  uniformly  bounded.
 \end{enumerate}    
\end{Lemma}
All items except the uniform semiconcavity were proved in \cite{WZ}.
The uniform semiconcavity was proved in \cite{AIPS} only for the
family  $(\fui_\ep)_{\ep\in[0,1]}$ but the proof for the families $(\phi_\ep)_{\ep\in[0,1]}$
is similar.

We will need the following

\begin{Lemma}\label{convergeC1}
Suppose  the sequence $\fui_{\ep_n}$ of solutions of
\eqref{eq:HJcv}
converges $C^0$ to $\phi_0$. Assume that $\phi_0$ is
differentiable in an open set $V$. Then $D\fui_{\ep_n}$ converges to
$D\phi_0$ uniformly in every compact subset of $V$.
\end{Lemma}
This is an immediate consequence of Lemma \ref{lip-semi} and

\begin{Theorem}\cite{Roc}, Theorem 25.7.

Let $f_n$ be a sequence of differentiable convex functions
converging pointwise to a differentiable function $f$. Then $Df_n$
converges pointwise to $Df$, and in fact uniformly on compact subsets.

\end{Theorem}
\subsection{On the HJ equation}
\label{sec:hj-equation}
A result of Bernard \cite{B} gives the existence
of a smooth critical subsolution $f$ of the Hamilton-Jacobi equation, that is,
$$ H(x,Df(x)) \leq c.$$
Moreover, $f$ can be constructed so that the inequality is strict outside the Aubry set $\cal A$ (it has to be an equality on the Aubry set).
The main consequence for our purposes is that
\begin{equation}
  \label{fsubL}
  \bL(x,v)=L(x,v)+c-Df(x).v\geq L(x,v)+H(x,Df(x))-Df(x).v \geq 0.
\end{equation}
for all $(x,v)\in\T^d\times\R^d$, and it is zero if and only if $ (x,v)$ belongs to the Aubry set, in other words, here, $(x,v)=(\gamma_i(t),\dot\gamma_i(t))$ for some $i$ and $t$.
The Lagrangian $\bL$ has the same Euler Lagrange flow and Aubry set as
$L$ with Peierls barrier $\bh(x,y)=h(x,y)+f(x)-f(y)$. The
corresponding Hamiltonian is $\bH(x,p)=H(x,p+Df(x))$. So $\phi$ be a
viscosity solution for $H$ if and only if $ \fui=\phi-f$ is a viscosity solution
for $\bH$.
The following Lemmas were proved in \cite{AIPS}
\begin{Lemma}\label{preliminar}
  Let $\phi$ be a viscosity solution of the Hamilton-Jacobi equation \eqref{eq:HJsv}, and let $ \fui=\phi-f$. Then

\begin{enumerate}
\item $\bh(x,y)\ge 0$, with equality if and only if $x,y\in\ga_i$ for some $i$.
\item $\fui $ is constant on each $\gamma_i$.
\item If $x\in\T^d$ is a local minimum of $\fui $, then there exists $i$ such that $x\in\gamma_i$.
\end{enumerate}
\end{Lemma}

\begin{Lemma}\label{stablemanifold2}
If\ $\phi $ is a viscosity  solution to the Hamilton-Jacobi equation
\eqref{eq:HJsv} and $\fui=\phi-f$ has a local minimum at $\ga_i$,
then there is a neighborhood $V$ of $\ga_i$ such that
 \[\phi(x) =\phi(x_i) +h(x_i,x) \]
for $x\in V$.

This implies that $(x,D\phi(x))$ belongs to the unstable manifold of
$(\ga_i(0), \frac{\partial L}{\partial v}(\dot\ga_i(0)))$ under the
Hamiltonian flow, and that $\phi$ is $C^3$ on $V$.
\end{Lemma}

\begin{Lemma}
\label{caracterizacion2}
Let $\phi $ be a viscosity  solution of the Hamilton-Jacobi equation
\eqref{eq:HJsv}, such that $\{\ga_1,\ldots,\ga_r\}$ is the set of orbits where
$\fui=\phi-f$ has a local minimum, then for any $i>r$, there
is $j\le r$ such that
\begin{equation}\label{eq:final}
  \phi(x_i)=\phi(x_j)+h(x_j,x_i).
\end{equation}
and therefore
\begin{equation}\label{eq:gonza}
  \phi(x)=\min_{1\le j\le r}\phi(x_j)+h(x_j,x).
\end{equation}
\end{Lemma}
\begin{proof} Reordering the periodic orbits, we may assume
  \[\fui(x_{r+1})\le\fui(x_{r+2})\le\cdots\le\fui(x_m).\]
We prove that for any $i>r$ there is $j\le r$ such that
$\fui(x_i)=\fui(x_j)+\bh(x_j,x_i)$, which implies \eqref{eq:final}.

As hypothesis of induction we assume that for $l\le i$, there is $j\le r$
such that $\fui(x_l)=\fui(x_j)+\bh(x_j,x_l) $. Suppose
that $\fui(x_{i+1})<\fui(x_j)+\bh(x_j,x_{i+1})$ for all $j\le r$.
From the domination condition we have that
$\fui(x_{i+1})\le\fui(x_l)+\bh(x_l,x_{i+1}) $ for any $l$, if we had an
equality for some $l \le i$, 
\begin{eqnarray*}
\fui(x_{i+1}) & = & \fui(x_l)+\bh(x_l,x_{i+1}) \\
              & = &  \fui(x_j)+\bh(x_j,x_l)+\bh(x_l,x_{i+1}) 
\end{eqnarray*}
for some $j\le r$ and then  $\fui(x_{i+1})=\fui(x_j)+\bh(x_j,x_{i+1})$,
in contradiction with our assumption.
So we have $\fui(x_l)<\fui(x_{i+1})+\bh(x_{i+1},x_l) $ for all $l \le i$.
On the other hand, it is obvious that
$\fui(x_{i+1})<\fui(x_l)+\bh(x_l,x_{i+1}) $ for $l\geq i+2$.
It follows then that there is a small neighbourhood
 $V_{i+1}$ of $\ga_ {i+1}$ such that if $x$ is in $V_{i+1}$ then
$$\fui(x) = \fui(x_{i+1})+\bh(x_{i+1},x),$$
so that $\fui$ has a local minimum at $x_{i+1}$,
a contradiction for $i+1>r$.

For $x\in\T^d$ let  $1\le i\le m$ be such that $\phi(x)=\phi(x_i)+h(x_i,x)$,
if $i>r$ let $j\le r$ be such that $\phi(x_i)=\phi(x_j)+h(x_j,x_i)$, then
\[\phi(x_j)+h(x_j,x_i)+h(x_i,x)=\phi(x_i)+h(x_i,x)=\phi(x)\le \phi(x_j)+h(x_j,x),\] 
and so $\phi(x)=\phi(x_j)+h(x_j,x)$.
\end{proof}
\begin{Lemma}\label{subsol}
  There is a smooth subsolution $g$ of \eqref{eq:HJsv} such that  
$D^2g(\ga_i(t))=D^2h(x_i,(\ga_i(t))$ for each $i\in[1,m]$.
\end{Lemma}
\begin{proof}
Let $h_i(x)=h(x_i,x)$, the local unstable manifold of $\Ga_i=(\ga_i,L_v(\ga_i,\dot\ga_i))$
is the (hamiltonian flow invarian) lagrangian submanifold graf $Dh_i$, so
  that $\fui_t(x,Dh_i(x))=(\phi_t(x),Dh_i(\phi_t(x)))$. For the linearized
  flow along $\Ga_i$ we have
  \[\frac d{dt} \begin{bmatrix}  D\phi_t(x_i)\\D^2h_i(\ga_i(t))D\phi_t(x_i)\end{bmatrix}
 = \begin{bmatrix} H_{px}(\Ga_i(t)) & H_{pp}(\Ga_i(t))\\- H_{xx}(\Ga_i(t))& -H_{xp}(\Ga_i(t))
  \end{bmatrix}
  \begin{bmatrix}  D\phi_t(x_i)\\D^2h_i(\ga_i(t)) D\phi_t(x_i) \end{bmatrix}\]
and so $S(t)=D^2h_i(\ga_i(t))$ satisfies the Riccati equation
\[\dot S+SH_{pp}\circ\Ga_i\ S+S H_{px}\circ\Ga_i+H_{xp}\circ\Ga_i\  S+H_{xx}\circ\Ga_i =0.\] 
  A sharp potential is a smooth functions $V:\T^d\to\R$ which
  is zero on the Aubry set $\cal A$ and positive outside of this set.
  By the observations following Theorem 3 in \cite{B} there exists a sharp potential $V$
  such that the critical value of $H+V$ is $c$, the Aubry set of
  $H+V$ is $\cal A$ and the linearized Hamltonian flow of $H+V$ along
  each $\Ga_i$  is the same of the one of $H$.
  Therefore, if $h_V$ is the Peierls barrier of $L-V$, then
  $D^2h_V(x_i,\ga_i(t))=D^2h_i(\ga_i(t))$.
  Let $F$ be a strict smooth subsolution of
  \begin{equation}\label{HJsharp}
    H(x,Du)+V(x)=c
  \end{equation}
According to subsection \ref{sec:hj-equation}, the Periers barrier of
  \[\tilde L(x,v)=L(x,v)+c-V(x)-DF(x)\cdot v\]
  is $\tilde h(x,y)=h_V(x,y)+F(x)-F(y)$.
Moreover $\tilde h(x,y)\ge 0$, with equality if and only if $x,y\in\ga_i$ for some $i$.
Thus the weak KAM solution of $\tilde L$ 
\[w(x):=\min_i \tilde h(x_i,x)=\min_i  F(x_i)+h_V(x_i,x)-F(x)\]
coincides with $F(x_i)+h_V(x_i,x)-F(x)$ and it is smooth, on a
neighbourhood $U_i$  of each $\ga_i$. 
Therefore the solution $\eta(x)=\min_iF(x_i)+h_V(x_i,x)$ of \eqref{HJsharp}
concides with $F(x_i)+h_V(x_i,x)$ and it is smooth on $U_i$.
Since $V$ is a sharp potential $\eta$ is a strict subsolution of \eqref{eq:HJsv}.  
Thus there is a smooth subsolution $g$ of \eqref{eq:HJsv} that coincides with
$\eta$ on a neighbourhood of each $\ga_i$ and so
\[D^2g(\ga_i(t))=D^2\eta(\ga_i(t))=D^2h_V(x_i,\ga_i(t))=D^2h_i(\ga_i(t)).\]
\end{proof}
\subsection{On the viscous HJ equation}
\label{sec:viscous-hj}
Let $\la^*=\min_j\la_j$. The following lemmas were proved in \cite{AIPS} 
\begin{Lemma}\label{l.estimate}
 \[c'_+(0)=\liminf_{\ep\To 0^+}\frac{c(\ep)-c}\ep\ge -\la^*\]
 \end{Lemma}

\begin{Lemma}\label{l.igualdad.p}
 Suppose that a sequence $(\fui_{\ep_n})$ of solutions of
 $\eqref{eq:HJcv}$ converges to $\phi_0$ and that  the function $\phi_0-f$ has a local minimum at $\gamma_i$;
then $\la_i=\la^*$ and
 \[\lim_{n\To\infty}\frac{c(\ep_n)-c}{\ep_n}=-\la^*.\]
\end{Lemma}
As a consequence of the Lemmas \ref{lip-semi}, \ref{preliminar}(3),
\ref{l.igualdad.p}
\[\lim_{\ep\To 0}\frac{c(\ep)-c}\ep=-\la^*.\]
\section{Proof of the main result}
\label{sec:proof}
\subsection{Proof of item (1)}
We assume that $\lim\limits_{\ep\To 0}\af(\ep)/\ep=a>0$
\begin{Proposition}\label{upper bound}
  Let $\phi_\ep$ be the solution to \eqref{eq:HJdv}, if $(\phi_{\ep_n})$ converges
  to $\phi_0$ for some sequence $\ep_n\To 0$, then
 \[\phi_0(x)\le \min\limits_{1\le j\le m}\la_j/a-\eta_j+h(x_j,x)\]
\end{Proposition}
\begin{proof}
  Let $\Phi$ be a $C^3$ function
that coincides with $h_j=h(x_j,\cdot)$ in a neighbourhood $V$ of $\ga_j$, 
$U(x)=-\dfrac{\partial H}{\partial p}(x,D\Phi(x))$ and  $X_\ep$ be the solution to  
\begin{equation}
  \label{eq:stoca0}
\begin{cases}
  dX_\ep(t) &=U(X_\ep(t)) dt+\sqrt{2\ep}\,dW(t)\\
X_\ep(0)&=x_j.
 \end{cases}
\end{equation}
By the It\^o's formula
\[\E(e^{-\af(\ep)\tau}\Phi(X_\ep(\tau)))=\E\Bigl(\int_0^\tau e^{-\af(\ep) s}
 (-\af(\ep)\Phi(X_\ep(s))+D\Phi(X_\ep(s))U(X_\ep(s))+\ep\lap\Phi(X_\ep(s)))ds\Bigr)\]
Given $\rho>0$,  let $\de_1>0$ be such that 
$\de{\|\Phi\|_{C^3}}\le\rho$. Since $\ga_j$ is a
hyperbolic attractor of the flow of $U$, shrinking $V_j$ there is a
Lyapunov function $W:V_j\To[0,\infty)$ vanishing exactly on $\ga_j$ 
with transversal Hessian positive definite such that
\[Dw(x)\cdot U(x)\le - \ka W(x),\quad\ka>0.\]
For $0<\de<\de_1$ sufficiently small let $B_\de=\{x\in V_j:W(x)\le \de^2\}$
and define the stopping time
\[\tau(\om)=\min\{s>0:X_\ep(s,\om)\not\in B_\de\}.\]
In the region $\{\de^2/2\le W(x)\le\de^2\}$ we have
\[DW(x)\cdot U(x)\le - \ka W(x)-\ka \de^2/2 <0.\]
\begin{align*}
  \phi_\ep(x_j)&\le\E\Bigl(\int_0^\tau e^{-\af(\ep) s}(L(X_\ep(s),-U(X_\ep(s)))+c)ds+
  e^{-\af(\ep)\tau}\phi_\ep(X_\ep(s))\Bigr)\\
 &=\E\Bigl(\int_0^\tau  e^{-\af(\ep) s}(-D\Phi(X_\ep(s))U(X_\ep(s)))ds +e^{-\af(\ep)\tau}\phi_\ep(X_\ep(s))\Bigr)\\
&=\E\Bigl( e^{-\af(\ep)\tau}[\phi_\ep(X_\ep(\tau))-\Phi(X_\ep(\tau))]
+\int_0^\tau e^{-\af(\ep) s}(-\af(\ep)\Phi(X_\ep(s))+\ep\lap\Phi(X_\ep(s)))ds \Bigr)
\end{align*}
For $s\in[0,\tau(\om)]$,
\[|\Phi(X_\ep(s,\om))-h_j(\ga_j(s))|, |\lap\Phi(X_\ep(s,\om))-\lap h_j(\ga_j(s))|\le\|\Phi\|_{C^3}\de\le \rho,\]
so that
\begin{multline*}
  \left|\E\Bigl(\int_0^{\tau}e^{-\af(\ep) s}(\af(\ep)\Phi(X_\ep(s))-\ep\lap\Phi(X_\ep(s)))ds\Bigr)-
\E\Bigl(\int_0^{\tau}e^{-\af(\ep) s}(\af(\ep)h_j(\ga_j(s))-\ep\lap h_j(\ga_j(s)))ds\Bigr)\right|\\
\le (1+\ep/\af(\ep))(1-\E(e^{-\af(\ep)\tau)})\rho.
\end{multline*}
Let $M=\sup\limits_{0<\ep<1}\|\phi_\ep-\Phi\|_\infty$, then
\[\phi_\ep(x_j)\le M \E(e^{-\af(\ep)\tau})+\E\Bigl(\int_0^\tau
  e^{-\af(\ep) s}(\ep\lap h_j(\ga_j(s)-\af(\ep)h_j(\ga_j(s)))ds\Bigr)+(1+\ep/\af(\ep))\rho \]
\begin{claim}
 $\lim\limits_{\ep\To 0}\E(e^{-\af(\ep)\tau})=0$ and if $f\in C(\overline B_\de(\ga_j))$, then
  \[\lim_{\ep\To 0}\af(\ep) \E\Bigl(\int_0^\tau
  e^{-\af(\ep) s}f(\ga_j(s))ds\Bigr)=\frac 1{T_j}\int_0^{T_j}f(\ga_j(s))ds.\]
\end{claim}
Letting  $\ep_n\To 0$, using the Claim we obtain
\[\phi_0(x_j)\le \frac 1{T_j}\int_0^{T_j}(\lap h_j(\ga_j(s)/a-h_j(\ga_j(s)))ds+(1+1/a)\rho=\la_j/a-\eta_j+(1+1/a)\rho\]
for any $\rho>0$ and so $\phi_0(x_j)\le\la_j/a-\eta_j$.
Since $\phi_0$ is a viscosity solution of \eqref{eq:HJsv}
\[\phi_0(x)=\min_j\phi_0(x_j)+h(x_j,x)\le \la_j/a-\eta_j+h(x_j,x).\]
\end{proof}
\begin{proof}[Proof of the Claim]
  \begin{align*}
 \E\Bigl[e^{-\af(\ep) \tau }\Bigr]&=\E\Bigl[e^{-\af(\ep) \tau }\chi_{\{\tau \le 1/\ep^2\}}\Bigr]+\E\Bigl[e^{-\af(\ep) \tau }\chi_{\{\tau >1/\ep^2\}}\Bigr]\\&
\le \PP(\tau \le 1/\ep^2)+e^{-\af(\ep)/\ep^2}
\le C e^{-c/\ep}/\ep^2+e^{-\af(\ep)/\ep^2 }
 \end{align*}
  where the last inequality follows by the estimates in \cite{F-W}.
  \begin{multline*}
      \af(\ep) \E\Bigl[\int _{0}^{\tau }e^{-\af(\ep) s}f(\ga_j(s))\,ds\Bigr]
=\af(\ep)  \int _{0}^{\infty }e^{-\af(\ep) s}f(\ga_j(s))\PP(\tau >s)\ ds\\
=\af(\ep) \int _{0}^{\infty }e^{-\af(\ep) s}f(\ga_j(s))\,ds
-\af(\ep) \int _{0}^{\infty }e^{-\af(\ep) s}f(\ga_j(s))\PP(\tau \le s)ds\\
\Bigl|\af(\ep) \int _{0}^{\infty }e^{-\af(\ep)
    s}f(\ga_j(s))\PP(\tau \le s)ds\Bigr|\le \max
|f|\ \af(\ep) \int _{0}^{\infty }e^{-\af(\ep) s}\PP(\tau \le
  s)\,ds=\max |f|\ \E\Bigl[e^{-\af(\ep) \tau }\Bigr] .
  \end{multline*}
  As $\ep\To 0$
  \begin{align*}
      \af(\ep)\int _{0}^\infty e^{-\af(\ep) s}f(\ga_j(s))\,ds&=
    \af(\ep)\sum_{k=0}^\infty e^{-\af(\ep) kT_j}\int_0^{T_j} e^{-\af(\ep) s}f(\ga_j(s))\,ds\\
    &=\frac{\af(\ep)}{1-e^{-\af(\ep)T_j}}\int_0^{T_j}  e^{-\af(\ep) s}f(\ga_j(s))\,ds\To
    \frac 1{T_j}\int_0^{T_j}f(\ga_j(s)\,ds
  \end{align*}
      \end{proof}
\begin{Lemma}\label{igualdad}
Suppose that a sequence $(\fui_{\ep_n})$, $\ep_n\To 0$, of solutions of
\eqref{HJSdv} converges to $\fui_0$.
Suppose that the function $\fui_0-f$ has a local minimum at $\gamma_i$; then 
\[\fui_0(x_i)\ge(\la_i -\la^*)/a-\eta_i .\]
\end{Lemma}
\begin{proof}
Let $\psi$ be a $C^3$ function that coincides with $\fui_0$ on a
neighbourhood  $V_i$ of each $\ga_i$ that is a local minimum of $\fui_0-f$.
Let
\[u_\ep(x)=-\frac{\partial H}{\partial p}(x,D\fui_\ep(x)).\]

Given $1\leq i\leq m$ such that  $\ga_i$ is a local minimum of
$\fui_0 - f$, let $X_\ep$ be the solution to
\begin{equation}
  \label{eq:stoca}
\begin{cases}
  dX_\ep(t) &=u_\ep(X_\ep(t))dt+\sqrt{2\ep}\,dW(t)\\
X_\ep(0)&=x_i.
 \end{cases}
\end{equation}
Given $\rho>0$,  let $\de_1>0$ be such that  $\de{\|\psi\|_{C^3}}\le\rho$.
As in Propoition \ref{upper bound} we choose a Lyapunov function
$W:V_i\to\R$ for the vector field  $\bar U(x)=-\frac{\partial H}{\partial  p}(x,D\fui_0(x))$
and define $B_\de(\ga_i)$ and the stopping time $\tau$ similarly.
Since $u_{\ep_n}$ converges uniformly to $\bar U$, in the region
$\{\de^2/4\le W(x)\le\de^2\}$ we have
\[DW(x)\cdot u_{\ep_n}(x)\le - \frac\ka 2 W(x)\le -\frac\ka 8\de^2<0.\]
Since $u_\ep(X_\ep(t))$ is the optimal control for the variational formulation of \eqref{HJSdv},
\[\fui_\ep(x_i)=\E\Bigl(e^{-\af(\ep)\tau}\fui_\ep(X_\ep(\tau))+
  \int_0^{\tau}e^{-\af(\ep)s}(L(X_\ep(s),-u_\ep(X_\ep(s)))+c(\ep))ds.\Bigr)\]
Since $-D\psi(x).u_\ep(x)\le L(x,-u_\ep(x))+H(x,D\psi(x))$ and
$H(x,D\psi(x))=c$ for $x\in V_i$, by the It\^o's formula
\begin{align*}
\psi(x_i)&=\E \Bigl( e^{-\af(\ep)\tau}\psi(X_\ep(\tau))+\int_0^\tau e^{-\af(\ep) s}(\af(\ep)\psi(X_\ep(s))-D\psi(X_\ep(s))u_\ep(X_\ep(s))-\ep\lap\psi(X_\ep(s))))ds\Bigr)\\
       &\le\E\Bigl( e^{-\af(\ep)\tau}\psi(X_\ep(\tau))+
\int_0^{\tau} e^{-\af(\ep) s}(\af(\ep)\psi(X_\ep(s)) +L(X_\ep(s),-u_\ep(X_\ep(s)))-\ep\lap\psi(X_\ep(s))+c)ds\Bigr).
\end{align*}
Defining $\psi_\ep=\psi-\fui_\ep$
\[\psi_\ep(x_i)\le \E \Bigl(e^{-\af(\ep)\tau}\psi_\ep(X_\ep(\tau))+
  \int_0^{\tau} e^{-\af(\ep)  s}(\af(\ep)\psi(X_\ep(s))-\ep\lap\psi(X_\ep(s)))ds\Bigr)
  +\frac{1-\E(e^{-\af(\ep)\tau})}{\af(\ep)} (c-c(\ep))\]
For $s\in[0,\tau(\om)]$,
\[|\psi(X_\ep(s,\om))-\fui_0(x_i)-h_i(\ga_i(s))|, |\lap\psi(X_\ep(s,\om))-\lap
h_i(\ga_i(s))|\le\|\psi\|_{C^3}\de\le\rho\]
so that
\begin{multline*}
  \left|\E\Bigl(\int_0^{\tau}e^{-\af(\ep) s}(\af(\ep)\psi(X_\ep(s))-\ep\lap\psi(X_\ep(s)))ds\Bigr)-
\E\Bigl(\int_0^{\tau}e^{-\af(\ep) s}(\af(\ep)(\fui_0(x_i)+h_i(\ga_i(s)))-\ep\lap h_i(\ga_i(s)))ds\Bigr)\right|\\
\le (1+\ep/\af(\ep)) (1-\E(e^{-\af(\ep)\tau}))\rho.
\end{multline*}
Let $M=\sup\limits_{0<\ep<1}\|\psi_\ep\|_\infty$, then
\begin{align*}
  \frac{c(\ep)-c(0)}{\af(\ep)}&
\le\frac{M\E(e^{-\af(\ep)\tau})-\psi_\ep(x_i)}{1-\E(e^{-\af(\ep)\tau})}+(1+\ep/\af(\ep))\rho\\
&+ \frac 1{1-\E(e^{-\af(\ep)\tau})}
\E\Bigl(\int_0^{\tau} e^{-\af(\ep)s}(\af(\ep)(\fui_0(x_i)+h_i(\ga_i(s))) -\ep\lap h_i(\ga_i(s))ds\Bigr)
\end{align*}
  Letting $\ep_n\To 0$, as in Propoition \ref{upper bound} we obtain
\[-\la^*/a\le \fui_0(x_i)+\eta_i -\la_i/a+(1+1/a)\rho\]
for any $\rho>0$ and so
\[\fui_0(x_i)\ge(\la_i -\la^*)/a-\eta_i.\]

\end{proof}
\begin{Proposition}\label{lower bound}
  Suppose that a sequence $(\phi_{\ep_n})$,  $\ep_n\To 0$ of solutions
  to \eqref{eq:HJdv} converges to $\phi_0$, then
  \[\phi_0\ge \min_{1\le i\le m}\la_i/a-\eta_i+h(x_i,x)\]
\end{Proposition}
\begin{proof}
Let $\fui_\ep=\phi_\ep+\dfrac{c(\ep)-c}{\af(\ep)}$ then $\fui_\ep$ is the
solution to \eqref{HJSdv}, and $(\fui_{\ep_n})$ converges to $\fui_0=\phi_0-\la^*/a$.
Let  $\{\ga_1,\ldots,\ga_r\}$ be the set of orbits where $\phi_0-f$
has a local minimum. For $1\le j\le r$ we have $\phi_0(x_j)\ge\la_j/a-\eta_j$. Thus 
by Lemma \ref{caracterizacion2}
\[\min_{1\le i\le m}\la_i/a-\eta_i+h(x_i,x)\le\min_{1\le j\le r} \la_j/a-\eta_j+h(x_j,x)
  \le \min_{1\le j\le r}\phi_0(x_j)+h(x_j,x)=\phi_0(x)\]
\end{proof}

\subsection{Proof of item (2)}
\label{proof2}

The solution to \eqref{eq:HJcv} is unique up to additive constants.
Thus, $U_\ep(x)=-\dfrac{\partial H}{\partial p}(x,D\fui_\ep(x))$ does
not depends on the particular solution $\fui_\ep$.
Let $X^x_\ep$ be the solution to
\begin{equation}
  \label{stoc}
\begin{cases}
  dX^x_\ep(t) &=U_\ep(X^x_\ep(t))dt+\sqrt{2\ep}\,dW(t)\\
X^x_\ep(0)&=x
\end{cases}
\end{equation}
Choose the solution $\fui_\ep$ of \eqref{eq:HJcv} such that $\fui_\ep(x_I)=0$.
Define the measure $\mu_x^\ep$ on $\T^d\times\R^d$ by 
\[\int_{\T^d\times\R^d}f\ d\mu_x^\ep=\af(\ep) 
  \E\Bigl(\int_0^\infty e^{-\af(\ep)s}f(X_\ep^x(s),-U_\ep(X_\ep^x(s)))ds\Bigr).\]
We denote $\tilde\mu_x^\ep=\pi_\#\mu_x^\ep$
\begin{Proposition}\label{lim-mu}
 The measures $\mu_x^\ep$ are probability measures, whose supports 
 are all contained in a common compact subset of $\T^d\times\R^d$. 
In particular, they are relatively compact in the space of probability
measures on $\T^d\times\R^d$ with respect to the weak convergence. 
Furthermore, $\mu_x^\ep$ weakly converges as $\ep\To 0$, to the measure
uniformly supported on $\ga_I$.
\end{Proposition}
\begin{proof}
  Since $\|\fui_\ep\|_{C^1}\le\varrho$ for any $\ep\in[0,1]$ and then 
  $\|U_\ep\|\le R=\Big\|\dfrac{\partial H}{\partial p}\Big|_{\T^d\times B_\varrho(0)}\Big\|$, 
  the support of any  $\mu_x^\ep$ is contained in $\T^d\times B_R(0)$. 

  By the It\^o's formula, for $\Phi\in  C^2(\T^d)$
  \begin{multline*}
    \E\Bigl(\int_0^\infty e^{-\af(\ep) s}\af(\ep)\Phi(X_\ep^x(s))ds\Bigr)-\Phi(x)=
    \E\Bigl(\int_0^\infty e^{-\af(\ep) s} (D\Phi(X_\ep^x(s))U_\ep(X_\ep^x(s))+
    \ep\lap\Phi(X_\ep^x(s)))ds\Bigr) 
  \end{multline*}
Thus
\begin{equation}\label{aprox-closed}
 \Bigl|\int_{\T^d\times\R^d}(D\Phi\cdot v-\ep\lap\Phi) d\mu_x^\ep\Bigr|=
  \af(\ep)\Bigl|\int_{\T^d}\Phi\ d\tilde\mu_x^\ep-\Phi(x)\Bigr|\le 
  2\af(\ep)\|\Phi\|_\infty.
  \end{equation}
Let $\psi\in C^1(T^d)$, given  $\de>0$ let $\Phi\in  C^2(\T^d)$ be such that 
$\|\psi-\Phi\|_{C^1}<\de$, 
\[\Bigl|\int_{\T^d\times\R^d}(D\psi-D\Phi)\cdot v\ d\mu_x^\ep \Bigr|
  \le\de \int_{\T^d\times\R^d}|v|\ d\mu_x^\ep \le R\de\]
\[\Bigl|\int_{\T^d\times\R^d}D\psi\cdot v\ d\mu_x^\ep\Bigr|\le 
    \Bigl|\int_{\T^d\times\R^d}D\Phi\cdot v\ d\mu_x^\ep\Bigr|+C\de 
    \le(2\af(\ep)+\ep) \|\Phi\|_{C^2}+C\de\]
If $\mu_x^{\ep_n}$ is weakly converging to $\mu$ for some  sequence $\ep_n\To 0$
\[\Big|\int_{\T^d\times\R^d}D\psi\cdot v\ d\mu\Big|\le C\de.\]
Since $\de>0$ is arbitrary, $\mu$ is closed. By 
$L(x,-U_\ep(x))+H(x,D\fui_\ep(x))=-D\fui_\ep(x)U_\ep(x)$ and 
\eqref{aprox-closed}
\begin{align*}
 \int_{\T^d\times\R^d}L+c\  d\mu_x^\ep &=
  \int_{\T^d\times\R^d}L+c(\ep)  d\mu_x^\ep +c-c(\ep)\\
  &=\int_{\T^d\times\R^d}(D\fui_\ep \cdot v-\ep\lap\fui_\ep) d\mu_x^\ep 
+\la_I \ep+o(\ep)=\la_I \ep+o(\ep)
\end{align*}
Letting $\ep_n\To 0$
\[\int_{\T^d\times\R^d}L+c\ d\mu=0.\]
If $\mu_i$ is the measure uniformly supported on $\ga_i$, then
$\mu=\displaystyle\sum_{i=1}^mk_i\mu_i$ with
$\displaystyle\sum_{i=1}^mk_i=1$, $k_i\ge 0$.

For the function $g$ given by Lemma \ref{subsol}
\begin{align*}
  \la_I \ep+o(\ep)=\int_{\T^d\times\R^d}L(x,v)+c\  d\mu_x^\ep
\ge \int_{\T^d\times\R^d}L(x,v)+H(x,Dg)\  d\mu_x^\ep\\\ge 
\int_{\T^d\times\R^d}Dg\cdot v\  d\mu_x^\ep=\int_{\T^d}\ep\lap g\  d\tilde\mu_x^\ep+o(\ep).
\end{align*}
Dividing by $\ep$ and letting $\ep_n\To 0$, 
\[\la_I\ge\int_{\T^d}\lap g\  d\tilde\mu=
  \sum_{i=1}^m\frac{k_i}{T_i}\int_0^{T_i}\lap g(\ga_i(t)) dt 
=\sum_{i=1}^mk_i\la_i,\]
and so $\mu=\mu_I$.
\end{proof}
\begin{Proposition}\label{sub}
  Let $\phi_\ep$ be the solution of \eqref{HJSdv}, then
  \[\limsup_{\ep\To 0}\phi_\ep\le h_I-\eta_I\] 
\end{Proposition}
\begin{proof}
Since $L(x,-U_\ep(x))+H(x,D\fui_\ep(x))=-D\fui_\ep(x)U_\ep(x)$
 \begin{align*}
 \phi_\ep(x)&\le \E_x\Bigl(\int_0^\infty e^{-\af(\ep) s}L(X^x_\ep(s),-U_\ep(X_\ep^x(s)))+c(\ep)\ ds\Bigr)\\
 &=-\E\Bigl(\int_0^\infty e^{-\af(\ep) s}(D\fui_\ep(X^x_\ep(s))U_\ep(X_\ep^x(s))+
   \ep\lap\fui_\ep)ds\Bigr) \\
   &=\fui_\ep(x)-\E\Bigl(\int_0^\infty e^{-\af(\ep) s}\af(\ep) (\fui_\ep(X^x_\ep(s)))ds
     \Bigr)
   =\fui_\ep(x)-\int_{\T^d}\fui_\ep d\tilde\mu_\ep^x.
 \end{align*}
 Letting $\ep\To 0$, by Proposition \ref{lim-mu} we obtain
\[\limsup_{\ep\To 0}\phi_\ep (x)\le h_I(x)-\eta_I.\]
\end{proof}

Let $u_\ep(x)=-\dfrac{\partial H}{\partial p}(x,D\phi_\ep(x))$ and 
 $Y_\ep^x$ be the solution to
\begin{equation}
  \label{stoc}
\begin{cases}
  dY_\ep^x(t) &=u_\ep(Y_\ep^x(t))dt+\sqrt{2\ep}\,dW(t)\\
Y_\ep^x(0)&=x
 \end{cases}
\end{equation}
Define the measure $\nu_x^\ep$ on $\T^d\times\R^d$ by 
\[\int_{\T^d\times\R^d}f\ d\nu_x^\ep=\af(\ep) 
  \E\Bigl(\int_0^\infty e^{-\af(\ep) s}f(Y_\ep^x(s),-u_\ep(Y_\ep^x(s)))ds\Bigr).\]
We denote $\tilde\nu_x^\ep=\pi_\#\nu_x^\ep$.
\begin{Proposition}\label{lim-nu}
 The measures $\nu_x^\ep$ are probability measures, whose supports 
 are all contained in a common compact subset of $\T^d\times\R^d$. 
In particular, they are relatively compact in the space of probability
measures on $\T^d\times\R^d$ with respect to the weak convergence.  
Furthermore, $\nu_x^\ep$ weakly converges as $\ep\To 0$, to the measure
uniformly supported on $\ga_I$.
\end{Proposition}
\begin{proof}
 The proof that a weak limit $\nu$ of $\nu_x^\ep$ as $\ep\To 0$ is
 closed is as in Proposition \ref{lim-mu}. Moreover 
\begin{align*}
  \int_{\T^d\times\R^d}L+c\ d\nu_x^\ep&
 =\af(\ep) \E\Bigl(\int_0^\infty e^{-\af(\ep) s}L(Y_\ep^x(s),-u_\ep(Y_\ep^x(s)))+c(\ep)\ ds\Bigr)+c-c(\ep)\\
  &=\af(\ep)\phi_\ep(x)+c-c(\ep)=\la_I\ep+o(\ep). 
\end{align*}
 Letting $\ep_n\To 0$, 
 \[\int_{\T^d\times\R^d}L+c\ d\nu=0.\]
 Thus $\nu=\displaystyle\sum_{i=1}^mk_i\mu_i$ with
 $\displaystyle\sum_{i=1}^mk_i=1$, $k_i\ge 0$.
 For the function $g$ given by Lemma \ref{subsol}
\begin{align*}
  \la_I \ep+o(\ep)=\int_{\T^d\times\R^d}L(x,v)+c\  d\nu_x^\ep
\ge \int_{\T^d\times\R^d}L(x,v)+H(x,Dg)\  d\nu_x^\ep\\\ge 
\int_{\T^d\times\R^d}Dg\cdot v\  d\nu_x^\ep=\int_{\T^d}\ep\lap g\  d\tilde\nu_x^\ep+o(\ep)
\end{align*}
Dividing by $\ep$ and letting  $\ep_n\To 0$,
\[\la_I\ge\int_{\T^d}\lap g\  d\tilde\nu=
  \sum_{i=1}^m\frac{k_i}{T_i}\int_0^{T_i}\lap g(\ga_i(t)) dt 
=\sum_{i=1}^mk_i\la_i\]
and so $\nu=\mu_I$. 
\end{proof}
\begin{Proposition}\label{super}
  Let $\phi_\ep$ be the solution of \eqref{HJSdv},  then
  \[\liminf_{\ep\To 0}\phi_\ep\ge h_I-\eta_I\] 
\end{Proposition}
\begin{proof}
\begin{align*}
 \phi_\ep(x)&= \E\Bigl(\int_0^\infty e^{-\af(\ep) s}L(Y_\ep^x(s),-u_\ep(Y_\ep^x(s)))+c(\ep)\ ds\Bigr)\\
 &\ge-\E\Bigl(\int_0^\infty e^{-\af(\ep) s}(D\fui_\ep(Y_\ep^x(s))u_\ep(Y_\ep^x(s))+\ep\lap\fui_\ep)ds\Bigr) \\
   &=\fui_\ep(x)-\E\Bigl(\int_0^\infty e^{-\af(\ep) s}\af(\ep) \fui_\ep(Y_\ep^x(s)))ds\Bigr)
     =\fui_\ep(x)-\int_{\T^d}\fui_\ep\ d\tilde\nu_x ^\ep
     \end{align*}
Letting  $\ep\To 0$, by Proposition \ref{lim-nu} we obtain
  \[\liminf_{\ep\To 0}\phi_\ep (x)\ge h_I(x)-\eta_I.\]
\end{proof}
 From Propositions \ref{sub} and \ref{super} we have that,
if $(\phi_{\ep_n})$ converges to $\phi_0$ for some sequence $\ep_n\To 0$, then
    \[\phi_0(x)=h_I(x)-\eta_I.\]


\begin{thebibliography}{A}
    \bibitem{AIPS} N. Anantharaman, R. Iturriaga, P. Padilla and H. S\'anchez Morgado.
\emph{Physical solutions of the Hamilton-Jacobi equation}
  Disc. Cont. Dyn. Sys. Series B, {\bf 5}
(2005), 513--528.

\bibitem{Bardi} M. Bardi, I. Capuzzo Dolcetta, Optimal control 
    and viscosity solutions of Hamilton-Jacobi-Bellman equations, 
Birkhausser, 1997. 

\bibitem{Barles} G. Barles,  Solutions de viscosit\'e des 
    \'equations de Hamilton Jacobi, Math\'ematiques et Applications 
    {\bf 17}, Springer 1994. 
  \bibitem{B} P. Bernard, \emph{Smooth critical 
 subsolutions of the Hamilton Jacobi equation}. 
 Math. Res. Lett. {\bf 14} (2007), no. 3, 503–511 
\bibitem{gonzalo} G. Contreras, \emph{Action Potential and Weak KAM 
     Solutions}, Calc. Var. Partial Differential Equations 
{\bf 13} (2001), no. 4, 427--458. 


 
\bibitem{FathiN} A. Fathi, Weak KAM theorem in Lagrangian 
dynamics. Preliminary Version Number 10, June 2008. 


 \bibitem{Flem} W. Fleming, M. Soner, Controlled Markov Processes 
and Viscosity Solutions, Springer 1993. 

\bibitem{F-W} M.I. Freidlin, A.D. Wentzell, Random Perturbations of 
  Dynamical Systems, Springer 1998. 

\bibitem{Diogo}  D. Gomes, \emph{A stochastic analog  of Aubry-Mather 
 theory}, Nonlinearity, {\bf 15} (2002), no. 3, 581--603. 

 
 \bibitem{Mane} R. Ma\~n\'e, \emph{Lagrangian flows: the dynamics 
  of globally minimizing orbits}, 
  International Congress on Dynamical Systems in Montevideo 
  (a tribute to Ricardo Ma\~n\'e), F. Ledrappier, J. Lewowicz, 
  S. Newhouse eds, Pitman Research Notes in Math., {\bf 362} (1996), 120--131. 
 Reprinted in Bol. Soc. Bras. Mat., {\bf 28}  (1997), no. 2, 141-153. 

 \bibitem{M} J. Mather, \emph{Action minimizing measures for positive 
  definite Lagrangian systems},  Math. Z., {\bf 207} (1991) 169--207.

\bibitem {MNT} H. Mitake, P. Ni, Hung V. Tran.
  Vanishing discount and viscosity selection problems for mechanical
  Hamilton--Jacobi equations. arXiv:2609.24009

 \bibitem{Roc}  T. Rockafellar,  Convex Analysis,  Princeton 
 University Press, 1972. 
\bibitem{WZ}  Z. Wang. and J. Zhang \emph{On the vanishing viscosity limit of
    Hamilton-Jacobi equations with nearly optimal discount.}
    SIAM J. Math. Anal. {\bf 58}, (2026) no. 5 4641--4669.
   \end{thebibliography}
\end{document}